\documentclass{amsart}
\usepackage{amssymb,amsmath,latexsym}
\usepackage{amsthm}
\usepackage{fontenc}
\usepackage{amssymb}
\numberwithin{equation}{section}

\newtheorem{theorem}{Theorem}[section]

\newtheorem{lemma}[theorem]{Lemma}

\begin{document}
\author{Alexander E. Patkowski}
\title{On a theorem of Moroz}

\maketitle
\begin{abstract} We offer an application of a theorem of Moroz, by establishing growth of summing coefficients up to $x$ of an $L$-function involving coefficients of Hecke $L$-functions. A similar result is given for the sum up to $x$ of the square coefficients of Hecke $L$-functions with non-genus character. Applications of these results are given for partition functions related to real quadratic fields.  \end{abstract}

% AMS keywords (used in AMS journals)

% AMS subject classifications (used in AMS journals)

\section{Introduction and main theorems}
For $K$ a number field of degree $n_K,$ Landau [6] established the ideal counting estimate
\begin{equation}\sum_{N(\mathfrak{a})\le x}1=c_Kx+O\left(x^{\frac{n_K-1}{n_K+1}}\right), \end{equation}
where $O_K$ is the ring of integers, and the sum is taken over ideals $\mathfrak{a}\subset O_K$ with norm $N(\mathfrak{a}).$ The constant $c_K$ can be explicity computed as the residue of the Dedekind zeta function $$\zeta_K(s):=\sum_{\mathfrak{a}\subset O_K}\frac{1}{N(\mathfrak{a})^s},$$ at $s=1.$ As usual we write $f(x)=O(g(x))$ if there is a positive constant $C$ such that $|f(x)|\le Cg(x).$ 
\par The purpose of this paper is to investigate sums up to $x$ of products of coefficients of Hecke $L$-functions when the character is non-trivial, and present their applications to partitions. In the case of the Dedekind zeta function coefficients $a_n(\chi_0),$ for the trivial character $\chi_0,$ it is known that [2, pg.55, Theorem 3],
\begin{equation}\sum_{n\le x}a_n(\chi_0)^2\sim Cx\log(x). \end{equation}
Here we again used standard notation $f(x)\sim g(x)$ to mean the ratio of $f(x)$ and $g(x)$ approaches $1$ in limit. The theorem we will utilize to obtain our main motivating result is given by Moroz. Let $\chi_n$ for $n\ge1$ be the Hecke Gr\"ossencharakter in a field $K_n.$ As in [8, eq.(2)], we define the convolution $L$-function over $k$ to be
\begin{equation} L(s,\chi_1,\chi_2)=\sum_{\mathfrak{n}}a_{\mathfrak{n}}(\chi_1)a_{\mathfrak{n}}(\chi_2)N_{k/Q}(\mathfrak{n})^{-s},\end{equation}
where
$$\sum_{N_{K_n/k}(\mathfrak{a})=\mathfrak{n}}\chi_n(\mathfrak{a}).$$

\begin{theorem} (Moroz [8]) Let $K=K_1\cdot K_2,$ be the composite of the fields $K_1$ and $K_2,$ linearly disjoint over $k.$ The degree given as $[K:k]=n_1\cdot n_2.$ Define the character of $K$ as 
\begin{equation}\chi(\mathfrak{a})=\chi_1\left(N_{K/K_1}(\mathfrak{a})\right)\cdot\chi_2\left(N_{K/K_2}(\mathfrak{a})\right)\end{equation}
Put 
\begin{equation}\Phi(s)=L_K(s,\chi)L(s,\chi_1,\chi_2)^{-1},\end{equation}
where $L_K(s,\chi)=\sum_{\mathfrak{a}}\chi(\mathfrak{a})N_{K/Q}(\mathfrak{a})^{-s}$ is the $L$-function associated with (1.4). Then $L_K(s,\chi)$ is a Hecke $L$-function of $K.$ Further, (i) $\Phi(s)$ is a meromorphic function in the half-plane $\Re(s)>\frac{1}{2}$ and has an Euler product decomposition absolutely convergent in this half-plane. (ii) in the case of two quadratic extensions, there exists a Hecke character $\dot\chi$ of $k$ such that $\Phi(s)=\zeta(2s,\dot\chi)h(s),$ where $h(s)$ is a rational function of $p_1^{-s}\cdots p_t^{-s}$ and the rational primes $p_1\cdots p_t$ are ramified in $K;$ and in this case $L(s,\chi_1,\chi_2)$ is a meromorphic function on the whole plane. \end{theorem}
Before we can prove our result, we will need the truncated Mellin-Perron formula [5, pg.151, Proposition 5.54].
\begin{lemma} Put $w(x)$ to be $1$ if $x>1,$ $\frac{1}{2}$ if $x=1,$ and $0$ otherwise. Then for $x>0,$ $x\neq1,$ $T>0$ and $c\in(0,2],$
\begin{equation}\frac{1}{2\pi i}\int_{c-iT}^{c+iT}x^s\frac{ds}{s}=w(x)+O\left(\frac{x^c}{T|\log(x)|}\right),\end{equation}
with implied constant. When $x=1$ we can omit $|\log(x)|.$
\end{lemma} 
In order to ensure there are no poles other than potentially $s=1$ when $\Re(s)>\frac{1}{2},$ of 
$$L(s,\chi_1,\chi_2)=\frac{L_K(s,\chi)}{\Phi(s)},$$
we will not need to assume the Grand Riemann Hypothesis (GRH) [5, pg.113] for $\Phi(s).$ For $\Phi(s)$ is an auxiliary factor typically expressed as an $L$-function at $2s.$
\begin{theorem} Let $K_1$ and $K_2,$ be linearly disjoint fields of degree two with non-trivial, unitary, order 2 characters $\chi_1$ and $\chi_2.$ Let $C_0$ be positive if $\chi(\mathfrak{a})=\chi_1\left(N_{K/K_1}(\mathfrak{a})\right)\cdot\chi_2\left(N_{K/K_2}(\mathfrak{a})\right)$ is trivial and zero otherwise. Then assuming the Lindel\"{o}f hypothesis for $\epsilon>0,$ 
$$\sum_{N_{k/Q}(\mathfrak{n})\le x}a_{\mathfrak{n}}(\chi_1)a_{\mathfrak{n}}(\chi_2)=C_0x+O\left(x^{\frac{1}{2}+\epsilon}\right),$$
as $x\rightarrow\infty.$
\end{theorem}

\begin{proof} We apply Lemma 1.2 to $L(s,\chi_1,\chi_2)$ with $c=1+\epsilon,$ $\epsilon>0,$
\begin{equation}\frac{1}{2\pi i}\int_{1+\epsilon-iT}^{1+\epsilon+iT}L(s,\chi_1,\chi_2)x^s\frac{ds}{s}=\sum_{N_{k/Q}(\mathfrak{n})\le x}a_{\mathfrak{n}}(\chi_1)a_{\mathfrak{n}}(\chi_2)+O\left(R(x,T)\right),\end{equation}
where $$R(x,T)=x^{1+\epsilon}\sum_{\mathfrak{n}}|a_{\mathfrak{n}}(\chi_1)a_{\mathfrak{n}}(\chi_2)|\frac{N_{k/Q}(\mathfrak{n})^{-1-\epsilon}}{T|\log(x/N_{k/Q}(\mathfrak{n}))|}.$$
If we select $\chi_1=\chi_2=\chi_0$ to be the trivial character in Theorem 1.1, then the lift character $\chi$ is also trivial, making $L_K(s,\chi)$ a Dedekind zeta function. Therefore, 
$$\sum_{\mathfrak{n}}a_{\mathfrak{n}}(\chi_0)a_{\mathfrak{n}}(\chi_0)N_{k/Q}(\mathfrak{n})^{-s}=\frac{\zeta_K(s,\chi)}{\Phi(s)},$$ and the Dedekind zeta function of the biquadratic compositum $K=K_1\cdot K_2$ has a pole of order one at $s=1.$ Now since $|a_{\mathfrak{n}}(\chi_1)a_{\mathfrak{n}}(\chi_2)|\le |a_{\mathfrak{n}}(\chi_0)a_{\mathfrak{n}}(\chi_0)|,$ we see that
$$\lim_{s\rightarrow 1^{+}}(s-1)L(s,\chi_1,\chi_2)\le \lim_{s\rightarrow 1^{+}}(s-1)\zeta_K(s,\chi)=c_K.$$ It follows that in this circumstance $L(s,\chi_1,\chi_2)$ must either have no pole or a simple pole at $s=1.$

Taking (1.7) and moving the line of integration to $\Re(s)=\frac{1}{2}$ thereby picking up the residue at the simple pole $s=1$ if it should exist, we obtain,
\begin{equation}\sum_{N_{k/Q}(\mathfrak{n})\le x}a_{\mathfrak{n}}(\chi_1)a_{\mathfrak{n}}(\chi_2)=C_0x+\frac{1}{2\pi i}\int_{\frac{1}{2}-iT}^{\frac{1}{2}+iT}L(s,\chi_1,\chi_2)x^s\frac{ds}{s}+O\left(R(x,T)\right).\end{equation}
The integral in the middle of the right side can be estimated using the Lindel\"of hypothesis. From [5, pg.116, Corollary 5.20], this says that for a general class of $L$-functions, if $\Re(s)=\frac{1}{2},$ and any $\epsilon>0,$
$$L(s,f)=O(q(f,s)^{\epsilon}),$$
where [5, pg.95, eq.(5.8)] says that $q(f,s)\le C(|s|+3)^d,$ $d\ge1.$ Hence under the Lindel\"of hypothesis, $L(s,f)=O((1+|t|)^{\epsilon}).$ We can estimate the integral in the middle of the right side of (1.8) by this estimate to show the vertical integral in $t$ is
\begin{align*}\int_{-T}^{T}|L(\frac{1}{2}+it,\chi_1,\chi_2)|\frac{x^{\frac{1}{2}+\epsilon}}{1+|t|}dt&=O\left(x^{\frac{1}{2}+\epsilon}\int_{-T}^{T}(1+|t|)^{\epsilon-1}\right)\\ &=O\left(x^{\frac{1}{2}+\epsilon}T^{\epsilon}\right).\end{align*}
The horizontal integral of $\Re(s)=\sigma$ is
$$\int_{\frac{1}{2}+\epsilon}^{1+\epsilon}|L(\sigma\pm it,\chi_1,\chi_2)|\frac{x^{\sigma}}{T}d\sigma=O\left(\frac{(1+|T|)^{\epsilon}}{T\log(x)}x^{1+\epsilon}\right).$$
Once selecting $T=x$ we see that the vertical integral gives the dominant growth of $O(x^{\frac{1}{2}+\epsilon}).$
\end{proof}
Consider an unramified prime $p$ in $K$ that splits in both $K_1$ and $K_2.$ If $N_{K/K_1}(\mathfrak{b})=\mathfrak{p_1},$ and $N_{K/K_2}(\mathfrak{b})=\mathfrak{p_2},$ then $\chi(\mathfrak{b})=\chi_1(\mathfrak{p_1})\chi_2(\mathfrak{p_2})$ for a prime ideal $\mathfrak{b}$ of $K.$ The coefficients of the Hecke $L$-function would then satisfy
 \begin{align*}a_p(\chi)&=\sum_{\mathfrak{b}|p}\chi(\mathfrak{b})\\
 &=\sum_{\mathfrak{b}|p}\chi_1\left(N_{K/K_1}(\mathfrak{b})\right)\cdot\chi_2\left(N_{K/K_2}(\mathfrak{b})\right)\\
 &=\sum_{\mathfrak{p_1}|p}\chi_1\left(\mathfrak{p_1}\right)\sum_{\mathfrak{p_2}|p}\chi_2\left(\mathfrak{p_2}\right)\\
 &=a_p(\chi_1)a_p(\chi_2).
 \end{align*}
This suggests a simple pole at $s=1$ if $a_n(\chi_2)=a_n(\chi_1),$ $a_p(\chi_1)a_p(\chi_2)=a_p(\chi_1)^2\ge0$ since $\sum_{p}a_p(\chi_1)^2p^{-1}=+\infty.$ 
\par
We were able to find a related result for coefficients of Hecke $L$-functions with non-genus character that will be useful for our applications.
\begin{theorem}Let the order 2 character $\bar\chi$ be a non-genus Hecke character of a field $K$ of degree two, and let $a_{n}(\bar\chi)$ be the coefficients of the associated Hecke $L$-function. Then assuming the Lindel\"{o}f hypothesis for $\epsilon>0,$ 
$$\sum_{n\le x}a_{n}(\bar\chi)^2=Cx+O\left(x^{\frac{1}{2}+\epsilon}\right),$$
as $x\rightarrow\infty.$
\end{theorem}
\begin{proof} By the Rankin-Selberg method, (e.g. [5, pg.132--133]), the $L$-function $\Re(s)>1$
$$\sum_{n=1}^{\infty}\frac{a_{n}(\bar\chi)^2}{n^s},$$
has the same order pole as $L(s, f\otimes f)$ at $s=1.$ Consider the Euler factors, since each prime $p$ splits in a number field $K$ into two distinct ideals $p\mathcal{O}_K=\mathfrak{p_1}\mathfrak{p_2},$ 
\begin{align*}L_p(s,f\otimes f)&=(1-\alpha_p^2p^{-s})^{-1}(1-\beta_p\alpha_pp^{-s})^{-1}(1-\alpha_p\beta_pp^{-s})^{-1}(1-\beta_p^2p^{-s})^{-1}\\
&=(1-\alpha_p^2p^{-s})^{-1}(1-\alpha_p\beta_pp^{-s})^{-2}(1-\beta_p^2p^{-s})^{-1}.
\end{align*}
Putting $\alpha_p=\bar\chi(\mathfrak{p_1}),$ $\beta_p=\bar\chi(\mathfrak{p_2}),$ we find 
$$L_p(s,\bar\chi^2)=(1-\bar\chi(\mathfrak{p_1})^2p^{-s})^{-1}(1-\bar\chi(\mathfrak{p_2})^2p^{-s})^{-1},$$
and if $\sigma$ is the Galois conjugation automorphism of $K,$ 
\begin{align*}
&(1-\bar\chi(\mathfrak{p_1})\bar\chi(\mathfrak{p_2})p^{-s})^{-2}=(1-\bar\chi(\mathfrak{p_1})\bar\chi(\mathfrak{p_1})^{\sigma}p^{-s})^{-2}\\
&=L_p(s,\chi\chi^{\sigma}).
\end{align*}
Here we used that fact that since $\bar\chi$ is a ray class character, $\mathfrak{p_1}=\mathfrak{p_2}^{\sigma},$ $\mathfrak{p_2}=\mathfrak{p_1}^{\sigma},$ and $\bar\chi(\mathfrak{a})^{\sigma}=\bar\chi(\mathfrak{a}^{\sigma}).$ The non-genus condition ensures the associated $L$-function $L_p(s,\bar\chi\bar\chi^{\sigma})$ is holomorphic at $s=1$ with no pole. It follows that $L(s,f\otimes f)=L(s,\bar\chi^2)L(s,\bar\chi\bar\chi^{\sigma})$ has a simple pole of order one due to the $L$-function $L(s,\bar\chi^2).$ Now applying the Mellin-Perron formula in the same manner as in Theorem 1.3 along with the Lindel\"of hypothesis gives the theorem.\end{proof}

\section{An application to partitions}
\par The first $q$-series known to be related to three real quadratic fields is [1, Theorem 1] for $|q|<1,$
\begin{equation}\sigma(q):=\sum_{n=0}^{\infty}\frac{q^{n(n+1)/2}}{(-q)_n}=\sum_{n=0}^{\infty}(-1)^nq^{n(3n+1)/2}(1-q^{2n+1})\sum_{j=-n}^{n}(-1)^jq^{-j^2}.\end{equation} 
Here the $q$-pochhammer has been used [4] $(z;q)_n=(z)_n=(1-z)(1-zq)\cdots(1-zq^{n-1}).$ The left side of (2.1) generates $D(n),$ the number of partitions of $n$ into distinct parts with even rank minus those with odd rank. The rank is the largest part minus the number of parts of a partition. It was further noted in [1, eq.(6.3)--(6.4)] (see also the follow up paper [10]),
\begin{equation}\sigma(q)=\sum_{9|j|<|6n+1|}(-1)^jq^{n(3n+1)/2-3j^2},\end{equation}
\begin{equation}\sigma(q)=\sum_{8|j|<|6n+1|}(-1)^{n+j}(-q)^{n(3n+1)/2-2j^2}.\end{equation}
The right side of (2.1) is known to be a Hecke theta function associated with $\mathbb{Q}(\sqrt{6}),$ (2.2) with $\mathbb{Q}(\sqrt{2}),$ and (2.3) with $\mathbb{Q}(\sqrt{3}).$ We can write for $K=\mathbb{Q}(\sqrt{2}),$ $N(\mathfrak{a})=x^2-2y^2,$
\begin{equation}\sum_{9|j|<|6n+1|}(-1)^jq^{n(3n+1)/2-3j^2}=\sum_{\mathfrak{a}\subset\mathcal{O}_K}\chi_1(\mathfrak{a})q^{\frac{N(\mathfrak{a})+1}{24}},\end{equation}
where
$$
\chi_1(\mathfrak{a}) = 
\begin{cases} 
(-1)^{y/6} & \text{if } \gcd(\mathfrak{a}, (6)) = 1, \\
0 & \text{otherwise.}
\end{cases}
$$
And for $K=\mathbb{Q}(\sqrt{3}),$ $N(\mathfrak{a})=x^2-3y^2,$
\begin{equation}\sum_{8|j|<|6n+1|}(-1)^{n+j}(-q)^{n(3n+1)/2-2j^2}=\sum_{\mathfrak{a}\subset\mathcal{O}_K}\chi_2(\mathfrak{a})q^{\frac{N(\mathfrak{a})+1}{24}},\end{equation}
where we can use the Kronecker symbol $\left(\frac{n}{m}\right)$ to write $\chi_2(\mathfrak{a})=\left(\frac{6}{x}\right)(-1)^{y/4}.$ Equation (2.4) can be obtained from [1, Lemma 3] with $D=2,$ minimal positive $(x_1,x_2)=(3,2),$ so that $-u/2<v\le u/2,$ $u\equiv1\pmod 6,$ and $v\equiv0\pmod6,$ for $u^2-2v^2=24n+1.$ Equation (2.5) can be obtained from [1, Lemma 3] with $D=3,$ minimal positive $(x_1,x_2)=(2,1),$ so that $-u/3<v\le u/3,$ $u\equiv1\pmod 6,$ and $v\equiv0\pmod4,$ for $u^2-3v^2=24n+1.$

\par The paper [3] identified $\sigma(q)$ as having the same coefficients as the Hecke $L$-function over all three subfields of $\mathbb{Q}(\sqrt{2},\sqrt{3}),$ and it is a simple fact that $\mathbb{Q}(\sqrt{2})\cap\mathbb{Q}(\sqrt{3})=\mathbb{Q}.$ 

\begin{theorem} Assuming the Lindel\"{o}f hypothesis for $\epsilon>0,$ 
$$\sum_{n\le x}D(n)^2=C_1x+C_2+O\left(x^{\frac{1}{2}+\epsilon}\right),$$
as $x\rightarrow\infty.$ For each integer $n,$ $D(n)=O\left(n^{\frac{1}{4}+\epsilon}\right).$
\end{theorem}
\begin{proof} From (2.1), we can write the re-write the right side such that for $K=\mathbb{Q}(\sqrt{6}),$ $N(\mathfrak{a})=x^2-6y^2,$
\begin{equation} \sigma(q)=\sum_{\mathfrak{a}\subset\mathcal{O}_K}\chi_3(\mathfrak{a})q^{\frac{N(\mathfrak{a})+1}{24}}, \end{equation}
where $$\chi_3(\mathfrak{a})=\left(\frac{-1}{x}\right)(-1)^{y/2}.$$ We may also write $\chi_3(\mathfrak{a})=(-1)^{(x-1)/2+y/2},$ if $x\equiv\pm1\pmod{6}.$ Should we find two positive elements $\alpha,$ $\beta,$ with $N(\alpha)\equiv N(\beta)\pmod{24},$ such that $\chi_3(\alpha)\neq\chi_3(\beta)$ we may conclude $\chi_3$ is non-genus. Consider $\alpha=1+0\sqrt{6},$ $N(\alpha)=1^2-6(0)^2=1,$ so that $\chi_3(\alpha)=(-1)^{(1-1)/2+0/2}=+1.$ Put $\beta=13+2\sqrt{6},$ $N(\beta)=13^2-6(2)^2=145\equiv1\pmod{24}.$ In this case $\chi_3(\beta)=\chi_3(13+2\sqrt{6})=(-1)^{(13-1)/2+2/2}=-1.$ The first part of the result now follows from Theorem 1.4, once we observe that
$$\sum_{n\le x}a_n(\chi_3)^2=\sum_{24n+1\le x}D(n)^2,$$
and 
$$\sum_{24n+1\le x}D(n)^2\sim\frac{1}{24}\sum_{n\le x}D(n)^2,$$ producing a constant $C_2$ due to scaling. The second part follows from taking the difference of the finite sum up to $x$ with itself up to $x-1,$ and using $D(n)^2\ge0.$ 
\end{proof}
In [9] we found the $q$-series
\begin{equation}\sum_{n=1}^{\infty}(q)_{n-1}(-1)^{n-1}q^{n(n+1)/2}=\sum_{n=1}^{\infty}(-1)^nq^{n(5n-1)/2}(1+q^n)\sum_{j=-n}^{n-1}(-1)^jq^{-j(3j+1)/2},\end{equation}
which turned out to be related to the factorization of $60n-1$ in $\mathbb{Q}(\sqrt{15}),$ as well as $\mathbb{Q}(\sqrt{5})$ and $\mathbb{Q}(\sqrt{3}).$ Let $L(n)$ be the number of partitions of $n$ such that each part occurs at most twice, the largest part is unique, and if $r$ occurs as a part then all smaller positive integers occur. Then the left side of (2.7) generates $L_o(n)-L_e(n),$ those partitions generated by $L(n)$ with an odd number of parts minus those with an even number of parts. \par As it turns out there is a companion to this interesting example of a $q$-series related to three real quadratic fields. Namely, from Lovejoy [7, Theorem 2, $k=1$] we have
\begin{equation}\sum_{n=0}^{\infty}(q)_{n}(-1)^{n}q^{n(n+1)/2}=\sum_{n=0}^{\infty}(-1)^nq^{n(5n+3)/2}(1-q^{2n+1})\sum_{j=-n}^{n}(-1)^jq^{-j(3j+1)/2},\end{equation}
which as it turns out is related to the factorization of $6(60n+11)$ in $\mathbb{Q}(\sqrt{15}).$ We take $D=15,$ with minimal positive $(x_1,y_1)=(4,1)$ in [1, Lemma 3], so that $-x/5<y\le x/5,$ and $x\equiv\pm9\pmod{30},$ $y\equiv\pm1\pmod{6}.$ It follows that for $K=\mathbb{Q}(\sqrt{15}),$ $N(\mathfrak{a})=x^2-15y^2,$
\begin{equation}\sum_{n=0}^{\infty}(q)_{n}(-1)^{n}q^{n(n+1)/2}=\sum_{\mathfrak{a}\subset\mathcal{O}_K} \chi_4(\mathfrak{a})q^{\frac{N(\mathfrak{a})+66}{360}},\end{equation}

where $\chi_4(\mathfrak{a})=(-1)^{(x+3)/6+(y\mp1)/6},$ if $x\equiv\pm9\pmod{30},$ $y\equiv\pm1\pmod{6}.$ Moreover, we obtain the factorization of $60n+11$ in $\mathbb{Q}(\sqrt{5})$ by selecting $D=5,$ with minimal positive $(x_1,y_1)=(9,4)$ in [1, Lemma 3] so that $-4x/10<y\le4x/10.$ Checking mod $5,$ we see when $y\equiv\pm1\pmod{6},$ $x^2=5y^2+60n+11\equiv11\pmod{5}\equiv1\pmod{5},$ so that $x\equiv\pm1\pmod{5}.$ Mod $4$ we can check that $x^2-5y^2\equiv(x^2-y^2)\pmod{4}\equiv3\pmod{4}$ since $4+4+3=11.$ This forces $x^2\equiv0\pmod{4},$ and $y^2\equiv1\pmod{4}.$ Checking mod $3$ we find $x^2-5y^2\equiv(x^2-2y^2)\pmod{3}\equiv2\pmod{3}$ since $3(3)+2=11,$ and so $x^2\equiv4\pmod{3},$ because $y$ is odd. Hence $1-5y^2\equiv2\pmod{3}$ implies $5y^2\equiv(1-2)\pmod{3},$ and since $3$ is coprime to $5,$ $y^2 \equiv1\pmod{3}.$ Therefore, $x\equiv\pm4,\pm14\pmod{30},$ $y\equiv\pm1\pmod{6}.$
\par We now turn to the factorization of $2(60n+11)$ in $\mathbb{Q}(\sqrt{3}).$ Taking [1, Lemma 3] with $D=3,$ with minimal positive $(x_1,y_1)=(2,1),$ gives $-x/3<y\le x/3.$ The scale $2$ is the smallest possible, since $N(\mathfrak{a})<0,$ gives $|x|<\sqrt{3}|y|,$ and this would violate the inequality from [1, Lemma 3]. Additionally, the fundamental unit in $\mathbb{Q}(\sqrt{3})$ is $2+\sqrt{3}$ with $N(2+\sqrt{3})=1,$ which is $1\pmod{3}.$ Indeed, $x^2\equiv1(60n+11)\equiv2\pmod{3},$ and $x^2\equiv2(60n+11)\equiv1\pmod{3}.$ Now $x^2-3y^2=x^2+y^2-4y^2\equiv(x^2+y^2)\pmod{4}\equiv2(60n+11)\equiv(4(5)+2)\pmod{4}\equiv2\pmod{4}.$ Hence $x^2\equiv1\pmod{4}$ and $y^2\equiv1\pmod{4}$ with $-x/3<y\le x/3$ forces $x\equiv\pm1\pmod{6},$ and $y\equiv\pm1\pmod{2}.$ 
\par Now the left side of (2.8) generates the same partitions as $L(n)$ but with the condition of the largest part unique removed, and weight multiplied by $-1.$ Let $M(n)$ be the number of partitions of $n$ such that each part occurs at most twice, and if $r$ occurs as a part then all smaller positive integers occur. Then the left side of (2.8) generates $M_e(n)-M_o(n),$ those partitions generated by $M(n)$ with an even number of parts minus those with an odd number of parts. By similar reasoning as done previously for $\sigma(q)$ we would expect the following result.
\begin{theorem} Assuming the Lindel\"{o}f hypothesis for $\epsilon>0,$ 
$$\sum_{n\le x}(M_e(n)-M_o(n))^2=C_1x+C_2+O\left(x^{\frac{1}{2}+\epsilon}\right),$$
as $x\rightarrow\infty.$ For each integer $n,$ $M_e(n)-M_o(n)=O\left(n^{\frac{1}{4}+\epsilon}\right).$
\end{theorem}
\begin{proof} We check to see if $\chi_4(\mathfrak{a})=(-1)^{(x+3)/6+(y\mp1)/6}$ where $N(\mathfrak{a})=x^2-15y^2,$ is non-genus. Notice that the Galois conjugate automorphism $\sigma(x+\sqrt{15}y)=x-\sqrt{15}y,$ would imply $\chi_4^{\sigma}=\chi_4$ should the character be genus. However, we find
$$\chi_4(x-\sqrt{15}y)=(-1)^{(x+3)/6+(-y\mp1)/6}=(-1)^{(x+3)/6-(y\pm1)/6}\neq\chi_4(x+\sqrt{15}y).$$ Since the character is non-genus and unitary, we may apply Theorem 1.4 similarly as before arguing in the same way.
\end{proof}
\begin{theorem} Assuming the Lindel\"{o}f hypothesis for $\epsilon>0,$ 
$$\sum_{n\le x}(L_o(n)-L_o(n))^2=C_1x+C_2+O\left(x^{\frac{1}{2}+\epsilon}\right),$$
as $x\rightarrow\infty.$ For each integer $n,$ $L_o(n)-L_e(n)=O\left(n^{\frac{1}{4}+\epsilon}\right).$
\end{theorem}
\begin{proof}
The character for the right side of (2.7) can be constructed similarly as its companion. We use the details from [9, Theorem 1.5] to find 
$$\chi_5(\mathfrak{a})=(-1)^{(x\mp3)/6+(y\mp1)/6},$$ where $x\equiv\pm3\pmod{30},$ $y\equiv\pm1\pmod{6},$ where $N(\mathfrak{a})=x^2-15y^2.$ Similar to the previous proof, we see action of the Galois conjugate automorphism on the character leads us to conclude it is variant, which tell us the character $\chi_5$ is non-genus and unitary.
\end{proof}

1390 Bumps River Rd. \\*
Centerville, MA
02632 \\*
USA \\*
ul. A. E. Ody\'{n}ca 47 \\*
02-606 Warsaw\\*
Poland\\*
E-mail: alexpatk@hotmail.com, alexepatkowski@gmail.com
\\*
Competing interests: The author declares none.
\\*
Funding statement: The author did not receive support for the submitted work.
\end{document}